\documentclass[11pt]{amsart}

\usepackage[margin=1.15in]{geometry}
\usepackage{amsmath,amssymb,amsthm}
\usepackage{xcolor}
\usepackage[colorlinks=true,linkcolor=blue!60!black,citecolor=blue!60!black,urlcolor=blue!60!black]{hyperref}

\newtheorem{theorem}{Theorem}
\newtheorem{lemma}{Lemma}
\newtheorem{corollary}{Corollary}
\theoremstyle{remark}

\newcommand{\RR}{\mathbb{R}}
\newcommand{\gap}{\Gamma}
\newcommand{\diam}{\operatorname{diam}}

\title{The infimum of the fundamental gap over convex
potentials in Euclidean space}

\author{Xuan Hien Nguyen}
\address[Xuan Hien Nguyen]{Iowa State University}
\email{\href{mailto:xhnguyen@iastate.edu}{\nolinkurl{xhnguyen@iastate.edu}}}
\thanks{X. H. Nguyen is partially supported by the Dio Lewis Holl Fund.}

\author{Alina Stancu}
\address[Alina Stancu]{Concordia University}
\email{\href{mailto:alina.stancu@concordia.ca}{\nolinkurl{alina.stancu@concordia.ca}}}
\thanks{A. Stancu is partially supported by the NSERC Discovery grant 2023-03926 and the FRQ grant 2025-364224.}
\begin{document}

\begin{abstract}
We prove that, for every bounded convex domain 
$\Omega\subset\RR^n$, $n\ge2$,
\[
\inf\bigl\{\gap(\Omega;V)\;:\;V\ \text{convex}\bigr\}
=\frac{3\pi^2}{\diam(\Omega)^2},
\]
where $\gap(\Omega;V)$ denotes the fundamental gap of the
Dirichlet operator $-\Delta+V$. Thus, the Andrews--Clutterbuck
bound is sharp on every fixed convex domain. Combined with the rigidity
theorem of Amato, Bucur, and Fragal\`a, this shows that constant potentials
are never minimizers of the fundamental gap when $n\ge2$. The infimum is approached by potentials of the form \(c_j\,d(\cdot,\ell_j)\) where \(c_j\to\infty\) and the lines \(\ell_j\) are parallel to and converge to a line containing a diameter chord of \(\Omega\).
\end{abstract}
\maketitle

\section{Introduction}\label{sec:statements}
We consider the low Dirichlet eigenvalues of the Schr\"odinger operator $- \Delta + V$ with convex potential $V$ on a bounded convex domain $\Omega \subset \RR^n$. This operator has a discrete spectrum $\lambda_1<\lambda_2\le\cdots$ with $\infty$ as its only accumulation point. We define the fundamental gap by
$\gap(\Omega;V)=\lambda_2-\lambda_1$. Andrews and Clutterbuck \cite{AC11}
proved the fundamental gap conjecture, i.e.
\begin{equation}
    \label{eq:fg}
\gap(\Omega;V)\;\ge\;\frac{3\pi^2}{D^2},\qquad D=\diam\Omega.
\end{equation}
The constant $3\pi^2/D^2$ is sharp and attained in the limit by thin cylinders of
diameter $D$ with $V=0$. Whereas much of the research on the subject has focused on constant potentials, here we fix a convex domain and let the potential vary to find the value of $\inf_V\gap(\Omega;V)$ and to determine whether the constant potentials are minimizers. In dimension one,
Lavine \cite{Lav94} proved that constant potentials are indeed
minimizers among convex potentials, thereby establishing the one-dimensional case of \eqref{eq:fg}. In dimension $n=2$, Amato, Bucur, and Fragal\`a in \cite[Remark 5]{ABF24} considered the square $\Omega = \{(x, y) \in \RR^2 : |x|+|y| <1\}$ of diameter 2 and constructed a sequence of convex potentials $V_j$ for which
\(
\lim_{j\to\infty}\Gamma(\Omega;V_j)
=\frac{3\pi^2}{4}
<\Gamma(\Omega;0)=\frac{3\pi^2}{2}
\). Our result extends their example to every bounded convex domain in every dimension $n\geq 2$. In hyperbolic space, the constant potential is not optimal either. Indeed, for every $n\ge2$ and $D>0$, Clutterbuck, J\"ackel, and Nguyen \cite{CJN25} constructed a convex domain of diameter $D$
in $\mathbb{H}^n$ and a convex potential whose gap is strictly smaller than
that of the constant potential.

Throughout, by a convex potential $V$ we mean a function
that is convex on a neighbourhood of $\overline{\Omega}$.
For a line $\ell\subset\RR^n$, we denote by $d(\cdot,\ell)$
the distance to $\ell$. The function $c\,d(\cdot,\ell)$
is convex on $\RR^n$ for every $c\ge0$. 
A diameter chord of $\Omega$ is a segment $[p,q]$ with
$p,q\in\overline{\Omega}$ and $|p-q|=\diam\Omega$. The following theorem is the main result of the paper. 

\begin{theorem}\label{thm:euclid}
Let $\Omega\subset\RR^n$, $n\ge2$, be a bounded convex domain. Then
\begin{equation}\label{eq:infD}
\inf\bigl\{\gap(\Omega;V):V\ \text{convex}\bigr\}
=\frac{3\pi^2}{D^2},\qquad D=\diam\Omega.
\end{equation}
More precisely, for every $\varepsilon\in(0,\tfrac14)$ there is a line
$\ell_\varepsilon$, parallel to a diameter chord and at distance
at most $\varepsilon\,D$ from it, whose intersection with $\Omega$ has length
at least $(1-2\varepsilon)D$, such that
\[
\limsup_{c\to\infty}\ \gap\bigl(\Omega;\,c\,d(\cdot,\ell_\varepsilon)\bigr)
\;\le\;\frac{3\pi^2}{D^2}+C\,\varepsilon\,\frac{\pi^2}{D^2}
\]
with $C$ an absolute constant. If the open diameter chord itself lies in
$\Omega$ (e.g.\ if $\Omega$ is strictly convex) then, for $\ell$ the line
containing it,
$\lim_{c\to\infty}\gap\bigl(\Omega;c\,d(\cdot,\ell)\bigr)=3\pi^2/D^2$.
\end{theorem}
Combining \eqref{eq:infD} with the rigidity theorem of
Amato, Bucur, and Fragal\`a \cite[Theorem~29]{ABF24}, which gives $\gap(\Omega;0)>3\pi^2/D^2$, we get the following corollary.
\begin{corollary}\label{cor:const}
Let $\Omega\subset\RR^n$, $n\ge2$, be a bounded convex domain. Then no
constant potential is a minimizer of $V\mapsto\gap(\Omega;V)$ over
convex potentials.
\end{corollary}

The idea behind the result is simple. We force the eigenfunctions to behave as they would on a thin cylinder by choosing potentials $V_c=c\,d(\cdot,\ell)$, with $\ell$ a line close to a diameter chord and large $c$, which heavily penalize straying from $\ell$.

A similar potential was used in \cite{CJN25} and \cite{J26}. The distance to a geodesic is convex in Euclidean space and, more generally, on Hadamard manifolds. It is not convex on spheres, so this construction is not available there. 

For $V=0$, Amato, Bucur, and Fragal\`a
showed that equality $\gap(\Omega;0)=3\pi^2/D^2$ is achieved only when $n=1$ \cite[Theorem~29]{ABF24}. For general dimension and convex potentials, the question of equality is still open. We conjecture 
that $\gap(\Omega;V)=3\pi^2/D^2$ for a convex potential $V$ if
and only if $V$ is constant and $n=1$. 

\section{Proof of Theorem \ref{thm:euclid}}\label{sec:euclid}

The lower bound in \eqref{eq:infD} follows from the Andrews--Clutterbuck theorem \cite{AC11}: for every convex $V$ on
a convex $\Omega$, $\gap(\Omega;V)\ge3\pi^2/D^2$. We prove the upper bound here.

Fix $p,q\in\overline\Omega$ with $|p-q|=D$ and choose coordinates so that
$p=0$ and $q=De_1$. Write $x=(x_1,x')\in\RR\times\RR^{n-1}$ and denote
by $\Delta'$ the Laplacian in the transverse variables $x'$,
so that
$\Delta=\partial_{x_1}^2+\Delta'.$
For $w\in\RR^{n-1}$ and $\rho>0$, we denote by $B(w,\rho)$ the open ball
in $\RR^{n-1}$ centred at $w$ with radius $\rho$.

We first observe that $\Omega$ lies between the two hyperplanes orthogonal
to the chord $[p,q]$ through its endpoints. On this slab the operator
$-\Delta+V_c$ separates, which will give the lower bound for $\lambda_1$.
\begin{lemma}\label{lem:slab} In the coordinates chosen above,
$\Omega\subset S:=(0,D)\times\RR^{n-1}$.
\end{lemma}

\begin{proof}
If $x\in\Omega$ had $x_1>D$ then $|x-p|\ge x_1>D$, while if $x_1<0$ then
$|x-q|\ge D-x_1>D$. Both contradict $\diam\Omega=D$. Thus
$\Omega\subset\{0\le x_1\le D\}$ and, since $\Omega$ is open, it lies in
the open slab.
\end{proof}

For a line $\ell$ parallel to $e_1$, the potential $c\,d(\cdot,\ell)$
depends only on the transverse variable $x'$. The next lemma computes the
lowest eigenvalue of the resulting transverse operator on $\RR^{n-1}$.
\begin{lemma}\label{lem:transverse}
Let $A_c=-\Delta'+c\,|x'-w|$ be the Schr\"odinger operator on $L^2(\RR^{n-1})$, where
$n\ge2$, $c>0$, and $w\in\RR^{n-1}$ is fixed.
 Then $A_c$ has compact resolvent and its lowest eigenvalue is
$\lambda_1(A_c)=c^{2/3}\mu_1$, where
$\mu_1=\lambda_1(-\Delta'+|y|;\RR^{n-1})>0$. Moreover, for every $\rho>0$,
the lowest eigenvalue $\lambda_1(A_c;B(w,\rho))$ of $A_c$ on the ball
$B(w,\rho)$ with Dirichlet boundary condition satisfies
\begin{equation}\label{eq:trunc}
\lambda_1\bigl(A_c;B(w,\rho)\bigr)\;\le\;c^{2/3}\mu_1+o(1)
\qquad \text{as }c\to\infty .
\end{equation}
\end{lemma}

\begin{proof}
Since the potential $|y|\to\infty$, the operator $-\Delta'+|y|$
has compact resolvent.  For $R>0$, denote by $\mu_1(R)$ the lowest eigenvalue of
$-\Delta'+|y|$ on the ball $B_R$ of radius $R$ centred at the origin, with
Dirichlet boundary condition.

For a function $u$ of $x'$, we write $u(x')=v(y)$ with $x'-w=c^{-1/3}y$ and obtain
\[
A_cu(x')=c^{2/3}\bigl(-\Delta'v+|y|\,v\bigr)(y).
\]
Therefore $A_c$ has compact resolvent and $\lambda_1(A_c)=c^{2/3}\mu_1$.
The same change of variables maps the ball $B(w,\rho)$ onto the ball $B_R$
with $R=c^{1/3}\rho$, and $u$ vanishes on
$\partial B(w,\rho)$ exactly when $v$ vanishes on $\partial B_R$. Hence
\begin{equation}\label{eq:scale}
\lambda_1\bigl(A_c;B(w,\rho)\bigr)
=c^{2/3}\,\mu_1(R),\qquad R=c^{1/3}\rho.
\end{equation}
It remains to compare $\mu_1(R)$ with $\mu_1$.

Denote by $\chi_0$ the positive, $L^2$-normalized
ground state of $-\Delta'+|y|$ on $\RR^{n-1}$. Define
\[
T(R)=\int_{|y|\ge R/2}\chi_0^2 .
\]
Then $T(R)<1$ because $\chi_0>0$ on $B_{R/2}$,
and $T(R)\to0$ as $R\to\infty$ because $\chi_0\in L^2(\RR^{n-1})$.

Let $\theta$ be a smooth cutoff function with $\theta=1$ on $B_{R/2}$, $\theta=0$ outside $B_R$, and 
$|\nabla\theta|\le4/R$. We have the identity
\[
\int|\nabla(\theta\chi_0)|^2
=-\int\theta^2\chi_0\Delta'\chi_0+\int|\nabla\theta|^2\chi_0^2
\]
and the inequality
\[
\int\theta^2\chi_0^2\,dy
\ge\int_{B_{R/2}}\chi_0^2\,dy
=1-T(R).
\]
Together with the eigenvalue equation, these give
\[
\mu_1(R)\;\le\;
\frac{\int\bigl(|\nabla(\theta\chi_0)|^2+|y|\,\theta^2\chi_0^2\bigr)\,dy}
{\int\theta^2\chi_0^2\,dy}
= \mu_1+\frac{\int|\nabla\theta|^2\chi_0^2}{\int\theta^2\chi_0^2}
\le \mu_1+\frac{16R^{-2}\,T(R)}{1-T(R)} .
\]
Multiplying the preceding inequality by $c^{2/3}=R^2\rho^{-2}$ and using
\eqref{eq:scale} yields
\[
\lambda_1\bigl(A_c;B(w,\rho)\bigr)\;\le\;
c^{2/3}\mu_1+\frac{16\rho^{-2}\,T(R)}{1-T(R)} ,
\]
where the last term tends to $0$ as $c\to\infty$ because
$R=c^{1/3}\rho\to\infty$. This proves \eqref{eq:trunc}.
\end{proof}
We next show that $\Omega$ contains cylinders whose
length is arbitrarily close to its diameter and whose
axes are parallel to a fixed diameter chord.
\begin{lemma}\label{lem:tube}
For every $\varepsilon\in(0,\tfrac12)$ there exist $w_\varepsilon\in
\RR^{n-1}$, an interval $(\alpha,\beta)\subset(0,D)$ with
$\beta-\alpha\ge(1-2\varepsilon)D$, and $\rho_\varepsilon>0$ such that the
cylinder
$Z_\varepsilon=(\alpha,\beta)\times B(w_\varepsilon,\rho_\varepsilon)$
satisfies $Z_\varepsilon\subset\Omega$ and
$|w_\varepsilon|\le\varepsilon D$. If the open segment
$(p,q)$ lies in $\Omega$, one may take $w_\varepsilon=0$ and
$(\alpha,\beta)=(\varepsilon D,(1-\varepsilon)D)$.
\end{lemma}

\begin{proof}
Fix $z=(z_1, z')\in\Omega$ and, for $0<\varepsilon<1/2$, set $p_\varepsilon=(1-\varepsilon)p+\varepsilon z$,
$q_\varepsilon=(1-\varepsilon)q+\varepsilon z$. Since $z\in\Omega$ and $p,q\in\overline{\Omega}$,
the segment $\sigma_\varepsilon=[p_\varepsilon,q_\varepsilon]
$
lies entirely in $\Omega$ by convexity.
Since $q_\varepsilon-p_\varepsilon=(1-\varepsilon)De_1$, the segment $\sigma_\varepsilon$ is parallel to $e_1$ with length $(1-\varepsilon)D$.
Its transverse coordinate is constant along the segment and is given by $w_\varepsilon=\varepsilon z'$, thus $|w_\varepsilon|=\varepsilon|z'|\le\varepsilon|z-p|\le\varepsilon D$.

By compactness of $\sigma_\varepsilon$, there is $\rho_\varepsilon>0$ with
$\{x:d(x,\sigma_\varepsilon)\le\rho_\varepsilon\}\subset\Omega$. Let
$(\alpha,\beta)$ be the interior of the projection of $\sigma_\varepsilon$
to the $x_1$-axis, so that $\beta-\alpha=(1-\varepsilon)D
\ge(1-2\varepsilon)D$, and $(\alpha,\beta)\subset(0,D)$ by
Lemma~\ref{lem:slab}. Define the open cylinder
\[
Z_\varepsilon:=(\alpha,\beta)\times
B(w_\varepsilon,\rho_\varepsilon).
\]
Every point $(x_1,x')\in Z_\varepsilon$ is at
distance $|x'-w_\varepsilon|<\rho_\varepsilon$ from the point
$(x_1,w_\varepsilon)\in\sigma_\varepsilon$, hence
$Z_\varepsilon\subset\Omega$.

If $(p,q)\subset\Omega$, the segment
$[\varepsilon De_1,(1-\varepsilon)De_1]$ is a compact subset of $\Omega$,
and, applying the same argument
to this segment in place of $\sigma_\varepsilon$, we obtain
a cylinder of length $(1-2\varepsilon)D$ with
$w_\varepsilon=0$.
\end{proof}

\begin{proof}[Proof of Theorem \ref{thm:euclid}]
Fix $\varepsilon\in(0,\tfrac14)$ and let $w_\varepsilon$, $(\alpha,\beta)$,
and $\rho_\varepsilon$ be as in Lemma~\ref{lem:tube}.
Let $\ell_\varepsilon=\{(t,w_\varepsilon):t\in\RR\}$ and
$V_c=c\,d(\cdot,\ell_\varepsilon)=c\,|x'-w_\varepsilon|$, a convex
potential. By Lemma~\ref{lem:tube}, $\ell_\varepsilon$ is parallel to the
diameter chord $[p,q]$, at distance $|w_\varepsilon|\le\varepsilon D$ from
it, and $\ell_\varepsilon\cap\Omega$ has length at least
$\beta-\alpha\ge(1-2\varepsilon)D$.

\emph{Lower bound for $\lambda_1$.} We note that the potential does not depend on $x_1$. By Lemma~\ref{lem:slab} and domain
monotonicity of Dirichlet eigenvalues, and by separation of variables on
the slab $S$ and Lemma~\ref{lem:transverse}, we have
\[
\lambda_1(\Omega;V_c)\;\ge\;\lambda_1(S;V_c)
=\frac{\pi^2}{D^2}+c^{2/3}\mu_1 .
\]

\emph{Upper bound for $\lambda_2$.}
Let $Z_\varepsilon$ be the cylinder of Lemma~\ref{lem:tube},
and let $L_\varepsilon=\beta-\alpha\ge(1-2\varepsilon)D$.
By separation of variables,
\[
\frac{k^2\pi^2}{L_\varepsilon^2}
+\lambda_1\bigl(A_c;B(w_\varepsilon,\rho_\varepsilon)\bigr),
\qquad k=1,2,
\]
are Dirichlet eigenvalues of $-\Delta+V_c$ on $Z_\varepsilon$.
Since these two eigenvalues are distinct, the larger one is at least
$\lambda_2(Z_\varepsilon;V_c)$.
Hence, by domain monotonicity and Lemma~\ref{lem:transverse},
\[
\lambda_2(\Omega;V_c)
\le \lambda_2(Z_\varepsilon;V_c)
\le \frac{4\pi^2}{L_\varepsilon^2}
+\lambda_1\bigl(A_c;B(w_\varepsilon,\rho_\varepsilon)\bigr)
\le \frac{4\pi^2}{L_\varepsilon^2}
+c^{2/3}\mu_1+o(1)
\]
as $c\to\infty$.
To conclude, subtract the two eigenvalue estimates. The transverse terms $c^{2/3}\mu_1$ cancel and
\[
\limsup_{c\to\infty}\gap(\Omega;V_c)\;\le\;
\frac{\pi^2}{D^2}\left(\frac{4}{(1-2\varepsilon)^2}-1\right).
\]
Since
$\varepsilon<\tfrac14$, the elementary estimate
\[
\frac{4}{(1-2\varepsilon)^2}-1
=3+\frac{16\,\varepsilon(1-\varepsilon)}{(1-2\varepsilon)^2}
\;\le\;3+48\,\varepsilon
\]
 gives the claimed estimate with $C=48$.

Letting $\varepsilon\to0$ gives $\inf_V\gap\le3\pi^2/D^2$, which, together with the Andrews--Clutterbuck lower bound
\cite{AC11}, proves \eqref{eq:infD}.

If $(p,q)\subset\Omega$, Lemma~\ref{lem:tube} allows us to
take $w_\varepsilon=0$ for every $\varepsilon$, so that $\ell_\varepsilon$ is the line $\ell$ through $p$ and $q$. For the potentials $V_c=c\,d(\cdot,\ell)$, the
preceding upper bound holds for every fixed $\varepsilon \in (0, \tfrac{1}{4})$. Letting $\varepsilon\to0$ gives
\(
\limsup_{c\to\infty}\gap(\Omega;V_c)
\le\frac{3\pi^2}{D^2}.
\)
Together with the Andrews--Clutterbuck lower bound, this yields
\[
\lim_{c\to\infty}\gap(\Omega;V_c)=\frac{3\pi^2}{D^2}. \qedhere
\]
\end{proof}

\subsection*{Declaration of AI usage}
The idea for the potentials comes from \cite{CJN25}. Claude Fable 5.0 adapted it in August 2026 to obtain the proof in this paper. In December 2026, the authors used Claude Fable 5.2 for editing and
ChatGPT Astra 6.3 (OpenAI) for verification and shortening the proof of Theorem~\ref{thm:euclid}. The authors have checked and revised the manuscript. They take full responsibility for the content of the paper.


\begin{thebibliography}{ABF24}

\bibitem[ABF24]{ABF24}
V.~Amato, D.~Bucur, and I.~Fragal\`a,
\emph{The geometric size of the fundamental gap},
arXiv:2407.01341v2 (2025).

\bibitem[AC11]{AC11}
B.~Andrews and J.~Clutterbuck,
\emph{Proof of the fundamental gap conjecture},
J. Amer. Math. Soc. \textbf{24} (2011), 899--916.

\bibitem[CJN25]{CJN25}
J.~Clutterbuck, F.~J\"ackel, and X.~H. Nguyen,
\emph{Constant potentials do not minimise the fundamental gap on convex
domains in hyperbolic space}, arXiv:2512.17103 (2025).

\bibitem[J26]{J26}
F.~J\"ackel,
\emph{Constant potentials do not minimize the fundamental gap on convex
domains in negatively curved Hadamard manifolds}, arXiv:2602.01866 (2026).

\bibitem[Lav94]{Lav94}
R.~Lavine,
\emph{The eigenvalue gap for one-dimensional convex potentials},
Proc. Amer. Math. Soc. \textbf{121} (1994), no.~3, 815--821.

\end{thebibliography}
\end{document}